\documentclass[12pt,a4paper,reqno]{amsart}
\usepackage[marginratio=1:1,totalwidth=15.75cm,totalheight=22.275cm]{geometry}

\usepackage{amsthm}
\usepackage{graphicx}
\usepackage[colorlinks, linkcolor=blue, anchorcolor=blue, citecolor=blue]{hyperref}

\usepackage[shortlabels]{enumitem}

\usepackage{mathtools}
\mathtoolsset{showonlyrefs}

\numberwithin{equation}{section}

\usepackage{orcidlink}

\newtheorem{theorem}{Theorem}[section]

\newtheorem{lemma}[theorem]{Lemma}
\theoremstyle{remark}
\newtheorem{remark}[theorem]{Remark}
\newtheorem*{remark*}{Remark}

\theoremstyle{definition}

\newtheorem*{AI}{AI Use Disclosure}

\def\sing{\operatorname{Sing}}

\def\meas{\operatorname{meas}}

\def\sing{\operatorname{Sing}}

\renewcommand{\subset}{\subseteq}

\renewcommand{\phi}{\varphi}

\begin{document}

\title{A dynamical proof of escaping rigidity}
\author{Weiwei Cui\orcidlink{0000-0003-2505-4710}}
\email{weiwei.cui@sdu.edu.cn}
\address{Research Center for Mathematics and Interdisciplinary Sciences\\
Shandong University, Qingdao, 266237, China.}

\author{Lingrui Wang\orcidlink{0009-0007-4360-7338}}
\email{lrwang@sdu.edu.cn}
\address{Research Center for Mathematics and Interdisciplinary Sciences\\
Shandong University, Qingdao, 266237, China.}

\date{\today}

\thanks{
Cui was partially supported by NSFC (12522108) and Shandong Provincial NSF (2025HWYQ-021). Wang was supported by Shandong Postdoctoral Science Foundation (SDZZ-ZR-202501290).%
}

\newcommand{\lr}[1]{{\color{magenta}#1}}

\maketitle

\begin{abstract}
    Rempe (2009) proved that a transcendental entire function in class $\mathcal{B}$ cannot carry any invariant line fields on its escaping set and asked if there is a direct proof of this result without using the structure in the parameter space. In the present paper, we answer this question affirmatively by only using dynamical properties of the function.
\end{abstract}

\section{Introduction and the main results}\label{sec: introduction and results}
Let $f:\mathbb{C} \to \mathbb{C}$ be an entire function. The Fatou set $F(f)$ consists of points where the iteration $\{f^n\}$ forms a normal family locally, and Julia set $J(f)=\mathbb{C} \setminus F(f)$ is the complement of $F(f)$. The escaping set $I(f)$ of $f$ is defined as the set of points tending to infinity under iterates. These sets are the main studying objects in transcendental dynamics. We refer to \cite{bergweiler1} for an introduction to transcendental dynamics and to \cite{BR25} for various properties of the escaping set.

An invariant line field $\mu$ on $X$ with respect to $f$ is a measurable choice of tangents at each point such that $\mu$ is measurable and $|\mu(z)|=1$ a.e. on $X$, and
\[\mu(z)=\mu(f(z))\frac{\overline{f'(z)}}{f'(z)}.\]
This concept was introduced into complex dynamics by Ma\~n\'e, Sad and Sullivan \cite{mane2} in the study of rational dynamics. Absence of invariant line fields on the Julia sets implies density of hyperbolicity for rational maps.

In transcendental dynamics, it was long known that some entire functions can indeed support invariant line fields on their Julia sets. Such an entire function $f$ was first constructed by Eremenko and Lyubich \cite{eremenko4}. As a matter of fact, in this example the invariant line field is supported on $J(f)\cap I(f)$. However, Rempe proved that for a large class of interesting functions, the escaping set cannot support any invariant line fields.

More precisely, let $f$ be an entire functions with a bounded set of singular values, i.e., $f$ lies in the Eremenko-Lyubich class $\mathcal{B}$. This class of functions was introduced into dynamics by Eremenko and Lyubich \cite{EL92}. They also prove that for $f\in\mathcal{B}$, one has $I(f)\subset J(f)$. Then Rempe proved the following theorem \cite{Rem09}.




\begin{theorem}\label{thm: nilf on escaping sets}
    Let $f \in \mathcal{B}$. Then $I(f)$ supports no invariant line fields.  
\end{theorem}

 Theorem \ref{thm: nilf on escaping sets} was proved by showing the convergence of Thurston's algorithm. In the proof, holomorphic motion of a subset of $J(F)$ is involved. The question if there is a dynamical proof of Theorem \ref{thm: nilf on escaping sets} was then proposed (also see \cite[Problem 8.22]{BR25}). The paper of Chen, Jiang and Zhang \cite{CJZ13} gives a partial answer for the cosine family $\{f(z)=\lambda e^{iz}+\gamma e^{-iz}: \lambda, \gamma \neq 0 \}$. 

In this paper, we will give a direct proof of the above Theorem \ref{thm: nilf on escaping sets}.

\subsection*{Notations.} The notations below will be used frequently. 
\begin{itemize}
    \item $\meas({\cdot})$ denotes the two-dimensional Lebesgue measure;
    \item For $z \in \mathbb{C}$, $r>0$, $D(z,r)$ denotes the open Euclidean disk of radius $r$ around $z$;
    \item For $c \in \mathbb{R}$, $\mathbb{H}_{>c}$ denotes the right half plane $\{z \in \mathbb{C}: \mathrm{Re} \; z>c\}$. The half planes $\mathbb{H}_{<c}$, $\mathbb{H}_{\ge c}$, and $\mathbb{H}_{\le c}$ are defined analogously;
    \item In particular, $\mathbb{D}$ is the unit disk, and $\mathbb{H}$ is the right half plane $\mathbb{H}_{>0}$.
\end{itemize}

\subsection*{Sketch of proof.} 
Suppose on the contrary that the escaping set $I(f)$ of $f\in\mathcal{B}$ supports an invariant line field. By passing to the logarithmic transform $F$ of $f$, we obtain a $2\pi i$-periodic invariant line field $\mu$ with respect to $F$. The strong uniform expansion established by Eremenko and Lyubich, together with Koebe's distortion theorem, implies that $\mu$ is asymptotically constant near a density point $z_0$ (Lemma \ref{lm: convergence of area mean}). By considering inverse branches $g_n$, we trace $\mu$ along the orbit of $z_0$. The invariance of $\mu$ implies that $g_n$ pulls $\mu$ back by a rotation of angle $-2\theta_n$, with $\theta_n=\mathrm{arg} \; g'_n$. $\mu$ is almost parallel to $\mu(z_0)$ in a disk of definite radius, hence $\theta_n$ should also be asymptotically constant. In particular, its partial derivatives along both directions should be close to zero. By the Cauchy-Riemann equation, the rate of the harmonic conjugate $\log |g'_n|$ of $\theta_n$ decaying to zero along a horizontal ray cannot be too fast (Lemma \ref{lm: g'_n decays}). In fact, Lemma \ref{lm: g'_n decays} implies that $|g'_n(x+iy)|$ tends to $0$ slower than any power $x^{-\alpha}$, $\alpha>0$. Finally, the lower bound of decaying rate contradicts that $|g'_n(x+iy)|$ must tend to zero at order at least $O(1/x)$ by Eremenko-Lyubich estimate.

\section{Preliminaries}\label{sec: preliminaries}
\subsection{Distortion theorems}\label{ss: distortion theorems}
The following distortion theorems will be used frequently, which are known as Koebe's 1/4-Theorem and Koebe's Distortion Theorem (see, e.g., \cite[Theorem 1.3, Corollary 1.4]{Pom92}).
\begin{lemma}\label{lm: 1/4-theorem}
    Let $h: D(z,r) \to \mathbb{C}$ be univalent. Then 
    $$D\left(h(z), \frac{r}{4}|h'(z)|\right) \subset h(D(z,r)).$$
\end{lemma}

\begin{lemma}\label{lm: Koebe's distortion theorem}
    Let $h:D(z_0,r) \to \mathbb{C}$ be univalent. Then for every $0<\rho<1$, $z \in D(z_0,r)$, 
    \begin{equation}\label{eq: distortion on images}
        \frac{\rho}{(1+\rho)^2} |h'(z_0)|r \le |h(z)-h(z_0)| \le \frac{\rho}{(1-\rho)^2}|h'(z_0)|r,
    \end{equation}
    \begin{equation}\label{eq: distortion on derivative}
        \frac{1-\rho}{(1+\rho)^3}|h'(z_0)| \le |h'(z)| \le \frac{1+\rho}{(1-\rho)^3}|h'(z_0)|,
    \end{equation}
    and 
    \begin{equation}\label{eq: distortion on argument}
        \left|\mathrm{arg} \; \frac{h'(z)}{h'(z_0)}\right| \le \log \frac{1+\rho}{1-\rho}.
    \end{equation}
\end{lemma}

For a univalent function $h$ on $\mathbb{D}$, there is a well-known estimate on $|h''(0)|$ due to Bieberbach \cite{Bie16}.
\begin{lemma}[Bieberbach]\label{lm: Bieberbach}
    Let $h: \mathbb{D} \to \mathbb{C}$ be univalent, $h(0)=0$, $h'(0)=1$. Then $$|h''(0)| \le 4.$$
\end{lemma}

\subsection{Logarithmic transform}\label{ss: logarithmic transform}
Let $f \in \mathcal{B}$. There exists $R>0$ such that $\{f(0)\} \cup \overline{\sing} \subset D(0,R)$. Let $H=\mathbb{C} \setminus D(0,R)$, $W=f^{-1}(H)$. Then $f$ is a universal covering from every component of $W$ onto $H$. Let $V=\exp^{-1}(W)$. Eremenko and Lyubich \cite{EL92} showed that there is a $2\pi i$-periodic holomorphic mapping $F: V \to \mathbb{H}_{>\log R}$, such that $\exp \circ F=f \circ \exp$. Moreover, for every component $T$ of $V$, $F: T \to \mathbb{H}_{>\log R}$ is a conformal isomorphism. And $F$ satisfies the following 
\begin{equation*}
    |F'(z)| \ge \frac{1}{4\pi}(\mathrm{Re} \; F(z)-\log R), \quad z \in V.
\end{equation*}

The mapping $F: V \to \mathbb{H}_{>\log R}$ is called the logarithmic transform of $f$, and every component of $V$ is called a tract of $F$. Up to an affine conjugate, we may assume that $R=1$, i.e. $\sing \subset \mathbb{D}$, $F: V \to \mathbb{H}$, and 
\begin{equation}\label{eq: F'}
    |F'(z)| \ge \frac{1}{4\pi} \mathrm{Re}\; F(z), \quad z \in V. 
\end{equation} 
In this case, we say the logarithmic transform $F$ is normalized. 

For the logarithmic transform $F$, $J(F)=\{z \in V: F^n(z) \in V \text{ for all } n \ge 0\}$, and $I(F)=\{z \in J(F): \mathrm{Re} \; F^n(z) \to +\infty \}$.

\subsection{Invariant line fields}\label{ss: invariant line fields}
A measurable line field on $X$ is a measurable choice of real line in the tangent space at every $z \in X$. It is the same as a Beltrami differential 
$$\mu =\mu(z) \frac{d\bar{z}}{dz},$$
where $\mu(z)$ is a measurable function and $|\mu(z)|=1$ for a.e. $z \in X$. The line field $\mu$ is called $f$-invariant, if $f^*\mu=\mu$, i.e. 
$$\mu(z)=\mu(f(z))\frac{\overline{f'(z)}}{f'(z)}$$
for almost every $z$.  

\begin{lemma}[\cite{McM94}, Corollary 2.15]\label{lm: almost continuous almost everywhere}
    Let $\mu$ be a line field on $X \subset \mathbb{C}$. Then for $\epsilon>0$, $\eta>0$, and for almost every $z \in X$, there exists $r_0>0$, such that for every $0<r<r_0$, 
    \begin{equation}\label{eq: almost continuous}
        \frac{\meas{\{w \in D(z,r): |\mu(w)-\mu(z)|>\epsilon\}}}{\meas{D(z,r)}}<\eta.
    \end{equation}
\end{lemma}

\begin{remark}
    If \eqref{eq: almost continuous} is satisfied at $z$, then $\mu$ is said to be almost continuous at $z$. 
\end{remark}

Since the logarithmic transform $F$ is $2\pi i$-periodic, the following lemma is obvious.
\begin{lemma}\label{lm: 2pi i-periodic line field}
    If $\mu$ is an $F$-invariant line field on $J(F)$, then $\mu$ is invariant under the translation by $2\pi i$. 
\end{lemma}

\section{Proof of Theorem \ref{thm: nilf on escaping sets}}
In this section, we will prove Theorem \ref{thm: nilf on escaping sets}. Let $f \in \mathcal{B}$ whose escaping set $I(f)$ has positive Lebesgue measure. Suppose by contradiction that $I(f)$ carries an $f$-invariant lie field. Then the line field can be lifted to an $F$-invariant line field $\mu$ on $I(F)$, where $F$ is the logarithmic transform of $f$. Moreover, we may assume that $F$ is normalized. 

By Lemma \ref{lm: almost continuous almost everywhere}, Lebesgue's Density Theorem, and the invariance of $\mu$, there exists $z_0 \in I(F)$, the followings are satisfied.
\begin{enumerate}
    \item $\mathrm{Re} \; F^n(z_0)>12\pi$ for $n \ge 0$;
    \item $|\mu(z_0)|=1$;
    \item \eqref{eq: almost continuous} is satisfied.
\end{enumerate}

Write $z_n=F^n(z_0)$ and $z_n=x_n+i y_n$, $x_n, y_n \in \mathbb{R}$. Let $T_n$ be the tract of $F$ containing $z_n$. Since $F$ maps each tract onto $\mathbb{H}$ conformally, there is a holomorphic mapping $g_n:\mathbb{H} \to T_{n-1}$, sending $z_n$ to $z_{n-1}$. And $F \circ g_n(z)=z$
\begin{lemma}\label{lm: inverse of Fn}
    For every $n \ge 0$, there is an inverse branch $G_n: D(z_n, x_n/2) \to \mathbb{C}$ of $F^n$, sending $z_n$ to $z_0$.
\end{lemma}
\begin{proof}
    We construct $G_n$ by induction. It is obvious for $n=0$ since $F^0=\mathrm{id}$. 

    Suppose $G_{n-1}: D(z_{n-1}, x_{n-1}/2) \to \mathbb{C}$ is defined with $G_{n-1}(z_{n-1})=z_0$. It will be sufficient to show that $g_n(D(z_n, x_n/2)) \subset D(z_{n-1}, x_{n-1}/2)$ and define $G_n=g_n \circ G_{n-1}$.

    Indeed, by \eqref{eq: F'}, for every $z \in D(z_n, x_n/2)$, 
    $$|g'_n(z)| \le \frac{4\pi}{\mathrm{Re} \; z} \le \frac{8\pi}{x_n}.$$
    Hence 
    $$|g_n(z)-z_{n-1}| \le \frac{x_n}{2} \cdot \frac{8\pi}{x_n} = 4\pi.$$
    Since $x_n >12\pi$ by the choice of $z_0$, we have 
    $$g_n\left(D\left(z_n, \frac{x_n}{2}\right)\right) \subset D(z_{n-1}, 4\pi) \subset D\left(z_{n-1}, \frac{x_{n-1}}{2}\right).$$
\end{proof}


By the invariance of $\mu$, we have 
$$\mu(z_n)=\mu(z_0) \frac{(F^n)'(z_0)}{\overline{(F^n)'(z_0))}}=\mu(z_0) \frac{\overline{G'_n(z_n)}}{G'_n(z_n)}.$$
For $\zeta \in \mathbb{C}$, define $\mu_n(\zeta)=\mu(z_n+\zeta)/\mu(z_n)$. 
\begin{lemma}\label{lm: convergence of area mean}
    For every $R>0$, we have 
    \begin{equation}\label{eq: convergence of area mean}
        \varepsilon_n(R):=\sup_{0<r<R} \frac{1}{\pi r^2} \int_{|\zeta|<r} |\mu_n(\zeta)-1| \; d\meas{\zeta} \to 0 \quad \text{as} \quad n \to \infty. 
    \end{equation}
\end{lemma}
\begin{proof}
    Fix $R>0$. Let $n$ be sufficiently large with $x_n>2R$ so that $G_n$ is defined and univalent on $D(z_n, R)$. 

    By the invariance of $\mu$, 
    \begin{equation*}
        \begin{split}
            |\mu_n(\zeta)-1| & = \left|\frac{\mu(z_n+\zeta)}{\mu(z_n)}-1\right| \\
            & = \left| \frac{\mu(G_n(z_n+\zeta))}{\mu(z_0)} \frac{\overline{G'_n(z_n+\zeta)}}{G'_n(z_n+\zeta)} \frac{G'_n(z_n)}{\overline{G'_n(z_n)}}-1\right| \\
            & = \left|\frac{\mu(G_n(z_n+\zeta))}{\mu(z_0)} \frac{\overline{\phi_n(\zeta)}}{\phi_n(\zeta)}-1\right|,
        \end{split}
    \end{equation*}
    where $\phi_n(\zeta)=G'_n(z_n+\zeta)/G'_n(z_n)$. Applying \eqref{eq: distortion on derivative} and \eqref{eq: distortion on argument} to $G_n$ on $D(z_n, x_n/2)$ with $\rho=2R/x_n$, we have 
    \begin{equation}\label{eq: phi_n converge to 1 uniformly}
        \phi_n \to 1 \quad \text{as} \quad n \to \infty
    \end{equation}
    uniformly for $\zeta \in \overline{D(0,R)}$. Since $|\overline{\phi_n(\zeta)}/\phi_n(\zeta)|=1$, we have 
    \begin{equation*}
        \begin{split}
            |\mu_n(\zeta)-1|& \le \left| \frac{\mu(G_n(z_n+\zeta))}{\mu(z_0)} \frac{\overline{\phi_n(\zeta)}}{\phi_n(\zeta)}-1\right| \\ 
            & \le \left| \left(\frac{\mu(G_n(z_n+\zeta))}{\mu(z_0)}-1\right) \frac{\overline{\phi_n(\zeta)}}{\phi_n(\zeta)} + \left(\frac{\overline{\phi_n(\zeta)}}{\phi_n(\zeta)}-1\right)\right|\\ 
            & \le \left| \frac{\mu(G_n(z_n+\zeta))}{\mu(G_n(z_n))}-1\right|+ \left|\frac{\overline{\phi_n(\zeta)}}{\phi_n(\zeta)}-1\right|.
        \end{split}
    \end{equation*}
    Thus 
    \begin{equation}\label{eq: integral estimate}
        \begin{split}
            \frac{1}{\pi r^2} \int_{|\zeta|<r} |\mu_n(\zeta)-1| \; d \meas{\zeta} & \le \frac{1}{\pi r^2} \int_{|\zeta|<r} \left| \frac{\mu(G_n(z_n+\zeta))}{\mu(G_n(z_n))}-1\right| d \meas{\zeta} \\
            & \quad + \frac{1}{\pi r^2} \int_{|\zeta|<r} \left|\frac{\overline{\phi_n(\zeta)}}{\phi_n(\zeta)}-1\right| d \meas{\zeta}
        \end{split}
    \end{equation}
    For the latter integral in \eqref{eq: integral estimate}, \eqref{eq: phi_n converge to 1 uniformly} gives that 
    \begin{equation}\label{eq: integral 2 converges}
        \begin{split}
            \frac{1}{\pi r^2} \int_{|\zeta|<r} \left|\frac{\overline{\phi_n(\zeta)}}{\phi_n(\zeta)}-1\right| d \meas{\zeta} & \le \frac{1}{\pi r^2} \int_{|\zeta|<r} 4\sup_{|\zeta|<r} |\phi_n(\zeta)-1| d \meas{\zeta} \\
            & \le 4 \sup_{|\zeta|<R} |\phi_n(\zeta)-1| \\
            & \to 0
        \end{split}
    \end{equation}
    as $n\to\infty$. For the former integral in \eqref{eq: integral estimate}, for $0<r<R$, by \eqref{eq: distortion on images}
    $$D\left(z_0, \frac{2x_n r^2}{(x_n+2r)^2}|G'_n(z_n)|\right) \subset G_n(D(z_n,r)) \subset D\left(z_0, \frac{2x_n r^2}{(x_n-2r)^2}|G'_n(z_n)|\right) $$
    Put 
    $$\rho_n=\frac{2x_n r^2}{(x_n-2r)^2}|G'_n(z_n)|, \qquad \tilde{\rho}_n=\frac{2x_n r^2}{(x_n+2r)^2}|G'_n(z_n)|,$$
   The change of variable gives that, together with \eqref{eq: distortion on derivative},  
    \begin{equation*}
        \begin{split}
            & \frac{1}{\pi r^2} \int_{|\zeta|<r} \left| \frac{\mu(G_n(z_n+\zeta))}{\mu(G_n(z_n))}-1\right| \; d \meas{\zeta} \\
            & \qquad = \frac{1}{\pi r^2} \int_{G_n(D(z_n, r))} \left|\mu(z)-\mu(z_0)\right| |G'_n(z)|^{-2} d \meas{z} \\
            & \qquad \le \frac{C}{\pi \rho^2_n} \int_{D(z_0, \rho_n)} \left|\mu(z)-\mu(z_0)\right| d \meas{z},
        \end{split}
    \end{equation*}
    where $C(R,n)>0$ is a constant from Koebe's distortion theorem, depending only on the ratio $R/x_n$, and $C(R,n) \to 1$ as $n \to \infty$. For $\epsilon>0$, let
    $$D_1=\{z \in D(z_0, \rho_n): |\mu(z)-\mu(z_0)| > \epsilon\}, \quad D_2=D(z_0, \rho_n) \setminus D_1. $$
    Since $z_0$ satisfies \eqref{eq: almost continuous}, for $\epsilon>0$, $\eta \in (0,1)$, there exists an integer $N$ such that for $n \ge N$, 
    \begin{equation*}
        \frac{\meas{D_1}}{\meas{D(z_0, \rho_n)}}<\eta.
    \end{equation*}
    Moreover, $|\mu(z)-\mu(z_0)| \le 2$ on $D_1$ since $|\mu|=1$ a.e. on $\mathrm{supp} \;\mu$. Hence 
    \begin{equation}\label{eq: integral 1 converges}
        \begin{split}
            & \frac{1}{\pi r^2} \int_{|\zeta|<r} \left| \frac{\mu(G_n(z_n+\zeta))}{\mu(G_n(z_n))}-1\right| \; d \meas{\zeta} \\
            & \qquad \le \frac{C}{\pi \rho^2_n} \int_{D(z_0, \rho_n)} \left|\mu(z)-\mu(z_0)\right| d \meas{z} \\
            & \qquad \le \frac{C}{\pi \rho^2_n} \int_{D_1} \left|\mu(z)-\mu(z_0)\right| d \meas{z} \\
            & \qquad \quad +\frac{C}{\pi \rho^2_n} \int_{D_2} \left|\mu(z)-\mu(z_0)\right| d \meas{z} \\
            & \qquad \le 2C\eta+ C\epsilon. 
        \end{split}
    \end{equation}
    Now \eqref{eq: convergence of area mean} follows from \eqref{eq: integral 2 converges} and \eqref{eq: integral 1 converges}.
\end{proof}

Intuitively, Lemma \ref{lm: convergence of area mean} gives that $\mu$ is almost parallel to $\mu(z_0)$ on a set $G_n(D(z_n, R))$ which is almost a disk. By the invariance of $\mu$ and bounded distortion of $G_n$, $G_n$ acts at $\mu$ as a rotation of angle $-2\mathrm{arg} \; g'_n(z_{n})$. So $\mathrm{arg} \; G'_n$ should be close to $\mathrm{arg} \; G'_n(z_n)$. 

To fulfill this, suppose that $T_n$, $n \ge 0$ are tracts of $F$ such that $z_n \in T_n$. Recall that $g_n: \mathbb{H} \to T_{n-1}$ is the inverse branch of $F$ sending $z_{n}$ to $z_{n-1}$. Since $\mathbb{H}$ is simply connected, there is a branch of argument $\theta_n(w)=\mathrm{arg} \; g'_n(w)$.

\begin{lemma}\label{lm: estimate on theta'}
    Let $w =u+iv \in \mathbb{H}$, $u \ge x_{n}$. Then for $\zeta \in D(w,u/2)$, we have 
    \begin{equation}\label{eq: estimate on theta'}
        \left|\frac{\partial \theta_n(\zeta)}{\partial x}\right| \le \frac{8}{u}, \quad \left|\frac{\partial \theta_n(\zeta)}{\partial y}\right| \le \frac{8}{u}, \quad |D^2 \theta_n(\zeta)| \le \frac{64}{u^2}.
    \end{equation}
\end{lemma}
\begin{proof}
    Fix $\zeta=\xi+i\eta \in \mathbb{H}$. Consider 
    $$A(s)=\frac{g_n(\zeta+s\xi)-g_n(\zeta)}{\xi g'_n(\zeta)}.$$
    Then $A$ is univalent on $\mathbb{D}$, $A(0)=0$, and $A'(0)=1$. By Lemma \ref{lm: Bieberbach}, 
    $$\left|\frac{\xi g''_n(\zeta)}{g'_n(\zeta)}\right|=|A''(0)| \le 4.$$ 
    So for $\zeta \in \mathbb{H}$, 
    $$\left|\frac{g''_n(\zeta)}{g'_n(\zeta)}\right| \le \frac{4}{\mathrm{Re} \; \zeta}. $$
    By Cauchy-Riemann equation of $\log g'_n$, which is a single-valued holomorphic function on $\mathbb{H}$, 
    $$\frac{\partial \theta_n}{\partial x}=-\frac{\partial \log|g'_n|}{\partial y},$$ 
    and 
    $$\frac{\partial \theta_n}{\partial y}=\frac{\partial \log |g'_n|}{\partial x}. $$
    Hence, when $\zeta \in D(w ,u/2)$, 
    $$\left|\frac{\partial \theta_n(\zeta)}{\partial x}\right| \le \left|\mathrm{Im} \; (\log g'_n)'(\zeta)\right| \le \left|\frac{g''_n(\zeta)}{g'_n(\zeta)} \right| \le \frac{8}{u},$$ 
    and similarly, 
    $$\left|\frac{\partial \theta_n(\zeta)}{\partial y}\right| \le \frac{8}{u}.$$
    Write $B(\zeta)=g''_n(\zeta)/g'_n(\zeta)$, which is holomorphic on $\mathbb{H}$. For $\zeta \in D(w, u/2)$, 
    $$D(\zeta, u/4) \subset D(w, 3u/4).$$
    Thus for $t \in D(\zeta, u/4)$, 
    $$|B(t)| \le \frac{16}{u}.$$
    By Cauchy's estimate of $B'$ on $D(\zeta, u/4)$, we have 
    $$|B'(\zeta)| \le \frac{64}{u^2}.$$ 
    Note that 
    $$
    D^2 \theta_n =
    \begin{pmatrix}
        \mathrm{Im} \; B' & \mathrm{Re} \; B' \\
        \mathrm{Re} \; B' & -\mathrm{Im} \; B'
    \end{pmatrix}.
    $$
    Therefore, 
    $$|D^2 \theta_n(\zeta)| = |B'(\zeta)| \le \frac{64}{u^2}.$$
\end{proof}

Let 
$$E_n=\left\{u \in [x_{n}, +\infty): |g_n(u+i y_{n})-z_{n-1}| \le 2u|g'_n(u+i y_{n})|\right\}.$$
Note that $x_{n+1} \in E_n$ so $E_n$ is non-empty.

The estimate \eqref{eq: estimate on theta'} controls the growth of the derivative of $\log g'_n$. 
\begin{lemma}\label{lm: g'_n decays}
    \begin{equation}\label{eq: g'_n decays}
        \sup\left\{\left|u \cdot \mathrm{Re} \; \frac{g''_n(u+iy_{n})}{g'_n(u+iy_{n})}\right|: u \in E_n\right\} \to 0 \quad \text{as} \quad n \to \infty. 
    \end{equation}
\end{lemma}
\begin{proof}
    For $u \in E_n$, write $w=u+iy_{n}$. By the definition of $\mu_n$ and the invariance of $\mu$, for $\zeta \in \mathbb{H}$,
\begin{equation*}
    \frac{\mu(\zeta)}{\mu(z_{n-1})}=\mu_{n-1}(g_n(\zeta)-z_{n-1}) e^{-2i \theta_n(\zeta)}. 
\end{equation*}
By \eqref{eq: distortion on images} and  \eqref{eq: F'}, since $|g_n(w)-z_{n-1}| \le 2u|g'_n(w)|$, 
$$g_n(D(w,u/2)) \subset D((g_n(w)), 2u|g'_n(w)|) \subset D(z_{n-1}, 4u|g'_n(w)|) \subset D(z_{n-1}, 16\pi).$$
Thus we have, by putting $z=g_n(\zeta)-z_{n-1}$,  
\begin{equation}\label{eq: area mean estimate}
    \begin{split}
        & \frac{4}{\pi u^2} \int_{D(w,u/2)} \left|\frac{\mu(\zeta)}{\mu(z_{n-1})}-e^{-2i \theta_n(\zeta)}\right| \; d\meas{\zeta} \\
        & \quad =\frac{4}{\pi u^2} \int_{g_n(D(w,u/2))-z_{n-1}} \left|\mu_{n-1}(z)-1 \right| |g'_n(\zeta)|^{-2} d \meas{z} \\
        & \quad \le \frac{27}{\pi u^2 |g'_n(w)|^2} \int_{D(0,4u|g'_n(w)|)} |\mu_{n-1}(z)-1| d \meas{z} \\
        & \quad \le C' \varepsilon_n,
    \end{split} 
\end{equation}
where $\varepsilon_n=\varepsilon_{n-1}(16\pi) \to 0$ by \eqref{eq: convergence of area mean} and $C'=432$ is an absolute constant. 

For sufficiently large $n$, let $\delta_n=\sqrt{\varepsilon_n}+2\pi/x_{n}$. Then
$$2\pi \le x_{n}\delta_n \le u\delta_n, \quad \sqrt{\varepsilon_n} \le \delta_n, \quad \delta_n \to 0, \quad \text{as} \quad n \to \infty.$$ 
We can choose $k \in \mathbb{N}$ such that $u \delta_n \le 2k\pi \le 2u\delta_n$. By \eqref{eq: area mean estimate}, we have 
\begin{equation}\label{eq: difference exp theta_n}
    \frac{16}{\pi u^2}\int_{D(w,u/4)} \left|e^{-2i \theta_n(\zeta+2k\pi i)}-e^{-2i \theta_n(\zeta)}\right| \; d\meas{\zeta} \le 8C' \varepsilon_n,
\end{equation}
since $\mu$ is $2\pi i$-periodic by Lemma \ref{lm: 2pi i-periodic line field}. By \eqref{eq: estimate on theta'}, for $u\delta_n \le 2k\pi \le 2u\delta_n$, $\zeta \in D(w ,u/4)$, 
$$|\theta_n(\zeta+2k\pi i )-\theta_n(\zeta)| \le 32\delta_n < \frac{\pi}{2}. $$
Hence \eqref{eq: difference exp theta_n} gives 
\begin{equation}\label{eq: difference theta_n translation}
    \frac{16}{\pi u^2}\int_{D(w,u/4)} \left|\theta_n(\zeta+2k\pi i)-\theta_n(\zeta)\right| \; d\meas{\zeta} \le 16C' \varepsilon_n.
\end{equation}
$\theta_n(\zeta)=\mathrm{Im} \log g'_n(\zeta)$ is harmonic. Thus by the meas value property, for $u \in E_n$, \eqref{eq: difference theta_n translation} gives
\begin{equation}\label{eq: central difference}
    |\theta_n(w+2k\pi i)-\theta_n(w)| \le 16C' \varepsilon_n. 
\end{equation}
The Taylor formula of $\theta_n$ at $w$ gives that 
\begin{equation}\label{eq: Taylor}
    \theta_n(w+2k\pi i )-\theta_n(w)=2k\pi i \frac{\partial \theta_n(w)}{\partial y} + O\left(\frac{(2k\pi)^2}{u^2}\right)
\end{equation}
since $|D^2 \theta_n|=O(u^{-2})$ by \eqref{eq: estimate on theta'}. Recall that $u\delta_n \le 2k\pi \le 2u \delta_n$. Therefore, combining \eqref{eq: central difference} and \eqref{eq: Taylor}, we have 
\begin{equation}\label{eq: y-derivative of theta_n}
    \left| u \frac{\partial \theta_n(w)}{\partial y}\right| \le \frac{16C'\varepsilon_n}{\delta_n}+C'' \delta_n \le 16C' \sqrt{\varepsilon_n}+C'' \delta_n,
\end{equation}
which tends to $0$ as $n \to \infty$, independent of $u \in E_n$. 

Now by Cauchy-Riemann equation again, we have 
$$\frac{\partial \theta_n(w)}{\partial y}= \frac{\partial \log|g'_n(w)|}{\partial x}=\mathrm{Re} \; (\log g'_n)'(w)=\mathrm{Re} \; \frac{g''_n(w)}{g'_n(w)}. $$
So \eqref{eq: y-derivative of theta_n} yields 
\begin{equation*}
    \left|u \mathrm{Re} \; \frac{g''_n(w)}{g'_n(w)}\right| \le 16C'\sqrt{\varepsilon_n}+C'' \delta_n,
\end{equation*}
and \eqref{eq: g'_n decays} follows.
\end{proof}

Finally, we will show that \eqref{eq: g'_n decays} controls the rate of $|g'_n|$ decaying, which leads to a contradiction to \eqref{eq: F'}. 

By \eqref{eq: g'_n decays}, there is an integer $N \ge 0$ such that for $n \ge N$, 
$$\sup\left\{\left|u \cdot \mathrm{Re} \; \frac{g''_n(u+iy_{n})}{g'_n(u+iy_{n})}\right|: u \in E_n\right\} \le \frac{1}{2},$$
and especially, for $u \in E_n$, 
$$u \cdot \mathrm{Re} \; \frac{g''_n(u+iy_{n})}{g'_n(u+iy_{n})} \ge -\frac{1}{2}. $$

\begin{lemma}\label{lm: entire ray E_n}
    For $n \ge N$, $E_n=[x_{n}, +\infty)$. 
\end{lemma}
\begin{proof}
    Define  
$$q_n(u)=|g'_n(u+iy_{n})|, \quad P_n(u)=uq_n(u), \quad Q_n(u)=\int^{u}_{x_{n}} q_n(t) dt. $$
We have, whenever $2P_n(u) \ge Q_n(u)$, 
$$|g_n(u+iy_{n})-z_n| \le \int_{x_{n}}^{u} q_n(t) dt =I_n(u) \le 2P_n(u)=2u|g'_n(u+iy_{n})|.$$
So by \eqref{eq: g'_n decays},
$$u \frac{q'_n(u)}{q_n(u)}=u \mathrm{Re} \frac{g''_n(u+iy_{n})}{g'_n(u+iy_{n})} \ge -\frac{1}{2}. $$
Hence 
\begin{equation*}
    \begin{split}
        P'_n(u) & =q_n(u)+u q'_n(u) \\
        & =q_n(u) \left(1+ u \frac{q'_n(u)}{q_n(u)}\right) \\
        & \ge \frac{1}{2} q_n(u)=\frac{1}{2} Q'_n(u). 
    \end{split}
\end{equation*}
This implies that $2P_n-Q_n$ is non-decreasing on any interval $J \subset [x_{n}, +\infty)$, on which it is nonnegative. 

Note that $2P_n(x_{n})-Q_n(x_{n})=x_{n} q_n(x_{n}) >0$. We claim that $2P_n-Q_n$ has no zeros so that $2P_n-Q_n$ is non-decreasing on $[x_{n}, +\infty)$. Otherwise, let $u_*$ be its first zero on $(x_{n}, +\infty)$. Since $2P_n-Q_n$ is non-decreasing on $(x_{n}, u_*)$, we have 
$$0< 2P_n(x_{n}) \le 2P_n(u_*)-Q_n(u_*) =0, $$
which is a contradiction. 

Therefore, $2P_n-Q_n$ is nonnegative and non-decreasing on $[x_{n}, +\infty)$. Then for every $u \ge x_{n}$, 
\begin{equation*}
    \begin{split}
        |g_n(u+iy_{n})-z_n| & \le \int_{x_{n}}^{u} |g'_n(t+iy_{n})| dt = I_n(u) \\
        & \le 2P_n(u)=u |g'_n(u+iy_{n})|. 
    \end{split}
\end{equation*}
\end{proof}

Lemma \ref{lm: entire ray E_n} yields that for $u \ge x_{n}$,
$$\frac{q'_n(u)}{q_n(u)} \ge -\frac{1}{2u}.$$
Integrating from $x_{n}$ to $u_0 > x_{n}$ gives that 
$$q_n(u_0) \ge q_n(x_{n}) \sqrt{\frac{x_{n}}{u_0}}, $$
and 
$$P_n(u_0) =u_0 q_n(u_0) \ge q_n(x_{n}) \sqrt{x_{n} u_0} \to +\infty \quad \text{as} \quad u_0 \to +\infty. $$
However, by \eqref{eq: F'}, $P_n(u) \le 4\pi$ is uniformly bounded. This contradiction disproves the existence of the invariant line field $\mu$, and completes the proof of Theorem \ref{thm: nilf on escaping sets}.

\begin{AI}
    This work starts from August 2025 when the authors study absence of invariant line fields for some transcendental entire functions (a preprint will appear soon). Since then, the authors tried to follow McMullen's idea that uniform nonlinearity implies the absence of invariant line fields (\cite{McM94}). The authors established the convergence of the line field in disks with definite radius by themselves. The use of Cauchy-Riemann equation was suggested by ChatGPT (6.2 Astra). A suitable lower bound of the decaying rate (Lemma \ref{lm: g'_n decays}) was established, aided by ChatGPT (6.2 Astra), but the current version of this lemma was written and organized by the authors.

    The finished article and exposition has been completely organized and written by the authors, who take full responsibility for the content and correctness of the paper.
\end{AI}

\bibliographystyle{plain}
\bibliography{NILF-on-the-escaping-sets}
\end{document}